\documentclass[11pt,a4paper]{article}

\usepackage[T1]{fontenc}
\usepackage{lmodern}
\usepackage{amsmath,amssymb,amsthm}
\usepackage{graphicx}
\usepackage{algorithm}
\usepackage{algpseudocode}
\usepackage{hyperref}
\usepackage{xcolor}

\DeclareMathOperator{\Free}{Free}
\DeclareMathOperator{\Fixed}{Fixed}
\DeclareMathOperator{\OneSided}{One-sided}
\newcommand{\symfamily}[1]{\operatorname{#1}}

\newtheorem{theorem}{Theorem}
\newtheorem{lemma}[theorem]{Lemma}

\theoremstyle{definition}

\theoremstyle{remark}

\title{Counting polyominoes up to $n=72$}

\author{
    Toshihiro Shirakawa \thanks{\texttt{70ku51n@gmail.com}}
    \and
    Sora Kase \thanks{Japan Advanced Institute of Science and Technology, Japan \texttt{kasesora@jaist.ac.jp}}
    \and
    Ryuhei Uehara \thanks{Japan Advanced Institute of Science and Technology, Japan \texttt{uehara@jaist.ac.jp}}
}

\date{}

\begin{document}
\maketitle

\begin{abstract}
A polyomino is a finite, edge-connected set of unit squares on the square lattice (holes are allowed).
Polyominoes have long been studied in the recreational puzzle community. 
In particular, the problem of counting and enumerating distinct polyominoes consisting of $n$ unit squares has 
attracted considerable attention in combinatorics and enumerative mathematics. 
The number of fixed polyominoes, for which rotations and reflections are regarded as distinct, 
was previously known up to $n=70$. On the other hand, the number of free polyominoes, under the more natural convention that shapes 
related by rotations or reflections are identified, was previously known only up to $n=59$. 
In this paper, we present the counts of both fixed and free polyominoes up to $n=72$, 
obtained through algorithmic improvements and high performance computations.
\end{abstract}

\section{Introduction}

A polyomino is a finite, edge-connected set of unit squares on the square lattice (holes are allowed).
Since Golomb introduced the notion of polyominoes in 1954, 
they have played a significant role in puzzles and recreational mathematics \cite{Golomb1994,Gardner2009}.
We call a polyomino an $n$-omino when it contains $n$ unit squares.
One of the most basic problems related to the set of $n$-ominoes is the number of distinct $n$-ominoes.
For a survey of polyomino enumeration, see Chapter~14 of \cite{goodman2017handbook}.

The number changes depending on the definition of the term ``distinct''.
From the viewpoint of combinatorics, one of the most natural notions is called ``fixed'' polyominoes.
Two fixed polyominoes are distinct up to translations.
That is, two fixed polyominoes are equivalent if they can be mapped onto each other by translation, namely, rotations and flipping are not allowed.
For example, $\Fixed(1)=1$, $\Fixed(2)=2$, and $\Fixed(3)=6$, where $\Fixed(n)$ is the number of distinct fixed $n$-ominoes.
The counting of the exact values of $\Fixed(n)$ for large $n$ is investigated in the context of algorithms.
It is listed as A001168 in the Online Encyclopedia of Integer Sequences\footnote{https://oeis.org/}.
Recently, Barequet and Ben-Shachar computed $\Fixed(n)$ up to $n=70$ \cite{BarequetBenShachar2026}. 
(We note that $\Fixed(67)$ in \cite{BarequetBenShachar2026} has an error. The last digit is 4 instead of 6; see \cite{BarequetBenShachar2026b} for the details.)

Compared with fixed polyominoes, ``free'' polyominoes provide a more natural notion from 
the viewpoint of puzzles and recreational mathematics.
Two free polyominoes are considered equivalent if one can be mapped onto the other by a combination of translations, rotations, and reflections.
Let $\Free(n)$ be the number of distinct free $n$-ominoes, which is listed as A000105 in the Online Encyclopedia of Integer Sequences.
For example, $\Free(1)=1$, $\Free(2)=1$, and $\Free(3)=2$.
It is easy to see that $\Fixed(n)/8\le \Free(n)\le \Fixed(n)$, 
however, computation of the exact values of $\Free(n)$ for large $n$ is relatively 
more difficult than one for $\Fixed(n)$ because we have to take care of symmetric polyominoes.
In the previous work in \cite{Shirakawa2025}, Shirakawa computed $\Free(n)$ up to $n=59$.

In this paper, we extend these results up to $n=72$ for both $\Fixed(n)$ and $\Free(n)$.
To count the number of free polyominoes, we need not only the counts of fixed polyominoes but also 
the counts of polyominoes invariant under certain rotations and reflections. 
Using these results, we also extended the count of one-sided polyominoes and various symmetry classes of polyominoes up to $n=72$.


\section{Preliminaries}

\begin{figure}[tbhp]
\centering
 \includegraphics[bb=0 0 806 128,width=0.95\linewidth]{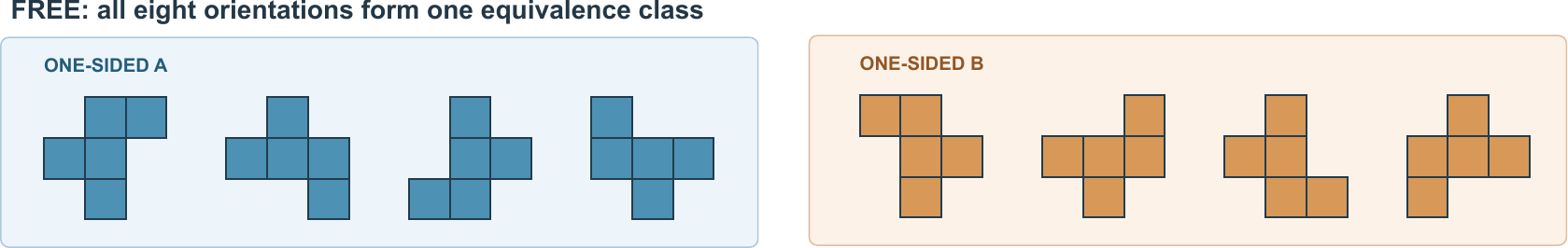}
 \caption{The eight orientations of the F-pentomino.}
 \label{fig:F_pentomino}
\end{figure}

As explained in the Introduction, a \emph{polyomino} is a finite, edge-connected set of unit squares on the square lattice.
Holes are allowed.
A polyomino is called an \emph{$n$-omino} if it consists of $n$ unit squares.
In particular, for small $n$, we call them \emph{monomino} ($n=1$), \emph{domino} ($n=2$), \emph{tromino} ($n=3$),
\emph{tetromino} ($n=4$), \emph{pentomino} ($n=5$), \emph{hexomino} ($n=6$), and so on.
We show an example of a pentomino, which is called F-pentomino, in \figurename~\ref{fig:F_pentomino}.
We say that a polyomino is \emph{fixed} when a pair of polyominoes are considered 
\emph{equivalent} if and only if one can be mapped onto the other by a translation.
Thus, in \figurename~\ref{fig:F_pentomino}, eight distinct fixed polyominoes are depicted.
When two polyominoes are considered equivalent if one can be obtained from the other by 
a translation and a rotation through a multiple of $90^\circ$, they form \emph{one-sided} polyominoes.
That is, we have two distinct one-sided polyominoes in \figurename~\ref{fig:F_pentomino}.
For \emph{free polyominoes}, two polyominoes are considered equivalent 
if one can be obtained from the other by a translation,
a rotation through a multiple of $90^\circ$, and possibly a reflection.

We denote the number of fixed, one-sided, and free $n$-ominoes by $\Fixed(n)$, $\OneSided(n)$, and $\Free(n)$, respectively.
The numbers of fixed, one-sided, and free polyominoes are listed in the 
well-known On-Line Encyclopedia of Integer Sequences (OEIS) as sequences A001168, A000988, and A000105, respectively.

\begin{figure}[tbhp]
\centering
 \includegraphics[bb=0 0 599 84,width=0.9\linewidth]{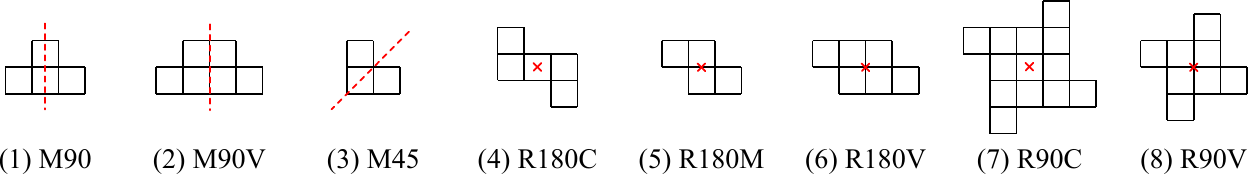}
 \caption{Examples illustrating the eight symmetry types.}
 \label{fig:symmetry}
\end{figure}

As in \cite{Shirakawa2025}, we use Burnside's lemma 
(also known as the Cauchy--Frobenius lemma) \cite{burnside1897,neumann1979} to count polyominoes. 
This approach exploits relations between the counts of polyominoes classified according to their symmetries. 
We distinguish the following eight symmetry types to count one by one (\figurename~\ref{fig:symmetry}):
\begin{enumerate}
 \item M90: mirror symmetry about the vertical line through cell centers,
 \item M90V: mirror symmetry about the vertical line through cell boundaries,
 \item M45: mirror symmetry about the diagonal line of angle $45^\circ$,
 \item R180C: $180^\circ$ rotational symmetry about the center of a unit square,
 \item R180M: $180^\circ$ rotational symmetry about the midpoint of a vertical edge of the square lattice,
 \item R180V: $180^\circ$ rotational symmetry about a vertex of a unit square,
 \item R90C: $90^\circ$ rotational symmetry about the center of a unit square, and 
 \item R90V: $90^\circ$ rotational symmetry about a vertex of a unit square.
\end{enumerate}
For each symmetry type $X$, let $X(n)$ denote the number of fixed $n$-ominoes invariant under a symmetry of 
the type $X$, counted up to translation only. Polyominoes with additional symmetries are also included.
For example, we can observe that $\symfamily{M90V}(2n)=\Fixed(n)$ for each $n$.
We note that $\symfamily{M90}(n)$ and $\symfamily{M45}(n)$ are listed as A346799 and A346800 
in the Online Encyclopedia of Integer Sequences and were previously known up to $n=60$ and $n=66$, respectively.
We let 
\begin{align*}
\symfamily{M}(n)&=\symfamily{M90}(n)+\symfamily{M90V}(n)+\symfamily{M45}(n),\\
\symfamily{R180}(n)&=\symfamily{R180C}(n)+2\symfamily{R180M}(n)+\symfamily{R180V}(n), \mbox{ and}\\
\symfamily{R90}(n)&=\symfamily{R90C}(n)+\symfamily{R90V}(n).
\end{align*}
Then we have the following lemma:
\begin{lemma}[\cite{burnside1897,neumann1979,Shirakawa2025}]
\label{lem:Burnside}
We have the following equations:
\begin{align*}
 \Free(n)&= \frac{1}{8}(\Fixed(n)+2\symfamily{M}(n)+\symfamily{R180}(n)+2\symfamily{R90}(n))\\
 \OneSided(n)&=\frac{1}{4}(\Fixed(n)+\symfamily{R180}(n)+2\symfamily{R90}(n))
\end{align*}
\end{lemma}
In Lemma \ref{lem:Burnside}, we note that 
the term $2\symfamily{M}(n)$ accounts for reflections in horizontal and vertical axes and in the two diagonal directions,
the factor $2$ multiplying $\symfamily{R180M}(n)$ accounts for rotation centers at the midpoints of horizontal and vertical lattice edges,
and the term $2\symfamily{R90}(n)$ accounts for rotations through $90^\circ$ and $270^\circ$.
We complete the calculation of them up to $n=72$.
That is, we improve 
$\Free(n)$ and $\OneSided(n)$ from $n=59$ to $n=72$ and $\Fixed(n)$ from $n=70$ to $72$.

\section{Computational environment}

The computation was performed on HAKUSAN,\footnote{Hakusan means ``white mountain'' in Japanese and 
is the name of the best-known mountain in Ishikawa Prefecture, where JAIST is located.} 
the high-performance computing system at the Japan Advanced Institute of Science and Technology (JAIST) \cite{jaistHakusan}.
Each CPU node contains two Intel Xeon 6980P processors operating at 2.0GHz, with 128 cores per processor and 1.5TiB of memory.
For our computation, each job used 64 CPU cores and was subject to a memory limit of 384GB.

\section{Computation details}

\subsection{Calculation for $\Fixed(72)$}

The computation to obtain the value of $\Fixed(72)$ is one of the most computationally demanding parts.
We reimplemented the transfer-matrix algorithm on a
$45^\circ$-rotated lattice developed by Barequet and Ben-Shachar \cite{BarequetBenShachar2026}.
By combining the following redundant frontier-state reduction (RED), storage optimizations, and parallel execution on 
a high performance computer in our university, we extended the enumeration of fixed polyominoes to $n=72$.

\paragraph{Redundant frontier-state reduction (RED).}
We reduce the number of frontier states by removing redundant cell information from their representations.
This operation does not remove cells from the partial polyomino: 
their contributions to its size and to the bounding-box contact flags have already been recorded and remain unchanged.

In the rotated coordinates
\[
u=x+y,\qquad v=x-y,
\]
adjacent cells differ by $(\pm1,\pm1)$.
We process columns in increasing order of $u$, and cells within each column in increasing order of $v$.
The frontier separates the processed cells from the undecided cells.
A state records the occupied frontier positions, their connectivity through the processed region, 
the bounding-box contact flags, and a generating polynomial whose coefficients count partial polyominoes by size.
Occupied frontier positions have the same component label exactly when they are connected through the processed region.

Let $U(c)$ denote the set of undecided cells adjacent to an occupied frontier cell $c$.
We may remove the entry for $c$ from the frontier representation if the following conditions hold:
\begin{enumerate}
\item $U(c)\ne\varnothing$;
\item every $z\in U(c)$ is also adjacent to another occupied frontier cell $c'\ne c$ with the same component label as $c$.
\end{enumerate}
The witness $c'$ may depend on $z$. Only the frontier entry for $c$ is cleared; 
the generating polynomial, contact flags, and connectivity labels of the remaining entries are retained.

For example, suppose that the three frontier cells $(u,r-2)$, $(u,r)$, and $(u,r+2)$ belong to the same component,
and that the relevant neighboring cells in column $u+1$ are undecided.
Each undecided neighbor of $(u,r)$ also has an adjacent representative of the same component at $(u,r-2)$ or $(u,r+2)$.
The entry for $(u,r)$ is therefore redundant in this case.

\paragraph{Why the reduction preserves the count.}
Consider a state $\sigma$ and the state $\sigma'$ obtained by one such deletion.
Compare their continuations under the same sequence of occupancy decisions, with further RED operations and pruning disabled.
Whenever an undecided neighbor $z$ of the deleted cell is processed, the witness $c'$ is still on the frontier:
a frontier cell is retired only after all its undecided neighbors have been processed.
Consequently, selecting $z$ connects it to the same processed component in both states.
Component mergers therefore agree.

It is also necessary to preserve component-closure decisions. Under the bottom-to-top sweep, 
a redundant cell below the top row has a witness above it that retires no earlier.
For a redundant cell in the top row, the required witness is two rows below it; 
these two positions retire within the same cell-processing step.
With a retirement order, deleting either redundant entry leaves the final outcome of that step unchanged: 
the state is continued, rejected, or accepted at the same step.
Thus, removing a redundant entry does not cause a component to close at an earlier processing step.
The completed width, size, and contact flags are also unchanged.

Hence, $\sigma$ and $\sigma'$ admit the same future occupancy decisions leading to valid completions, 
with the same recorded statistics.
Thus RED can be applied sequentially, with each eligibility test using the state after all preceding deletions.
Simultaneous deletion based on the original state is not valid in general, because two entries may serve as witnesses for each other.
Sequential composition preserves the continuation behavior.

\paragraph{Implementation and validation.}
We apply RED after the ordinary cell transition and retirement operations, and before evaluating the pruning bound.
States with identical resulting representations are merged by adding their generating polynomials.
The reduction is distinct from pruning: RED merges equivalent continuation states, whereas pruning rejects states that
cannot be completed within the size limit. Any pruning bound used after RED must remain valid for the reduced representation.

In our implementation, all frontier positions are inspected after a merger of distinct components.
Otherwise, only two selected positions near the current sweep location are inspected.
This selective application reduces the overhead of testing for redundancy.
Leaving a redundant entry in the state affects efficiency but does not affect correctness.

As computational checks, runs with and without RED produced identical bounding-box counts in tests 
with maximum sizes up to $N=40$, 
including tests with modified pruning and state-storage settings.
Additional small-instance comparisons disabled the connectivity-based pruning bounds to test RED separately.

The counting program was implemented in C++ using 192-bit integer coefficients.
The main computation to obtain the value of $\Fixed(72)$ was divided into 106 independent bounding-box runs, 
which were assigned to twelve job groups.
The workload distribution was estimated from measurements with a maximum size of $n=60$.
Within each job, frontier states were processed using bucket-based parallelization with eight phases.
The storage budget for in-memory data was set to 90GB; when this budget was exceeded, large buckets were spilled
to the NFS-backed home filesystem. This storage budget was distinct from the total memory usage of the process.

The twelve job groups required approximately 155 aggregate job-hours, corresponding to approximately 9909 allocated core-hours.
Their wall-clock times ranged from 9h9min to 19h2min.
The most time-consuming individual bounding-box run took 19h2min, while the maximum recorded resident set size
among the twelve jobs was approximately 184GiB. These figures exclude the additional reruns described in the computation-time subsection.

\subsection{Calculation for $\symfamily{M}(n)$, $\symfamily{R180}(n)$, and $\symfamily{R90}(n)$}

For calculation for mirror symmetric polyominoes,
we use the transfer-matrix algorithm which was described by Jensen \cite{Jensen2003} (see also \cite{goodman2017handbook}).
This algorithm maintains all possible polyomino boundaries that represent all possible configurations of 
the right side of the polyominoes. 
A similar idea is called a frontier-based search in the context of BDD/ZDD \cite{Minato2017,KawaharaEtAl2017,IwashitaEtAl2012}.
We note that our algorithm can be viewed as a form of dynamic programming in a broad sense:
it can count distinct patterns but cannot explicitly enumerate the patterns themselves.
For state encoding, we use the Motzkin-path representation described in 
Rib\'o Mor's doctoral thesis\cite[Sections~7.4--7.5]{ribo2005thesis}; see also \cite{BarequetBenShachar2026}.


To obtain $\symfamily{R180}(n)$, we use the transfer-matrix algorithm again.


Computing $\symfamily{R90C}(n)$ (OEIS:A348849) and  $\symfamily{R90V}(n)$ (OEIS:A348848) for $n\le 72$
 is relatively inexpensive compared with the other symmetry counts.

\subsection{Computation time}

Table~\ref{tab:computation-times} summarizes the computational resources used on HAKUSAN.
Here, $N$ denotes the maximum polyomino size included in a run:
each computation produces counts for sizes $n\le N$.
Every job was allocated 64 CPU cores. 
We distinguish aggregate job-hours, obtained by summing the wall-clock durations of individual jobs, from allocated core-hours,
obtained by multiplying these durations by 64.
Measured CPU time is the sum of user and system CPU times over all jobs.
Aggregate job-hours do not represent the elapsed time from the start of the first job to the completion of the last job.

\begin{table}[tb]
\centering
\small
\begin{tabular}{lrrrr}
\hline
Computation & $N$ & Job-hours & Allocated & CPU time \\
            &     &           & core-hours & (core-hours) \\
\hline
Fixed       & 71 & 118.8 & 7,604 & 6,549 \\
Fixed       & 72 & 154.8 & 9,909 & 9,761 \\
Symmetry counts & 71 & 23.0 & 1,471 & --- \\
Symmetry counts & 72 & 78.7 & 5,039 & --- \\
\hline
\end{tabular}
\caption{Computational resources used on HAKUSAN. CPU times and resource totals are approximate.
A dash indicates that measured CPU time was not recorded. 
The Fixed computation for $N=72$ excludes the additional reruns described in the text.}
\label{tab:computation-times}
\end{table}

For $N=71$, the fixed-polyomino computation consisted of 105 independent bounding-box runs distributed among ten jobs.
Individual job durations ranged from 4h57min to 23h18min.
The most time-consuming bounding-box run took 21h28min, and the maximum recorded resident set size 
among the jobs was approximately 258GiB.

For $N=72$, 106 bounding-box runs were distributed among twelve jobs.
Their durations ranged from 9h9min to 19h2min, and the maximum recorded resident set size was approximately 184GiB.
A defect in compressed storage required 18 bounding-box runs to be repeated with compression disabled.
These reruns used two additional jobs lasting 2h53min and 3h30min.
The $N=72$ totals in Table~\ref{tab:computation-times} include the initial runs affected by the defect but exclude these reruns.
Including the reruns, the allocated resources amounted to approximately 161.2 job-hours, or 10,318 allocated core-hours.
Measured CPU time for the reruns was not available.

The symmetry computations comprised four jobs for $\symfamily{R180}$ and one job each for $\symfamily{M90}$ and $\symfamily{M45}$.
Their individual durations are shown in Table~\ref{tab:symmetry-times}.
For $N=72$, two of the $\symfamily{R180}$ jobs reached the 16-hour time limit and were resumed from saved results.
The corresponding entries give the sums of the initial and resumed job durations, excluding queueing time.
Measured CPU times were not recorded for the symmetry jobs; we therefore report only wall-clock durations and allocated core-hours.

\begin{table}[tb]
\centering
\small
\begin{tabular}{lrr}\hline
Computation & $N=71$ & $N=72$ \\\hline
$\symfamily{R180}$, part 0/4 & 4h59min & 13h13min \\
$\symfamily{R180}$, part 1/4 & 4h39min & 29h30min \\
$\symfamily{R180}$, part 2/4 & 3h58min & 7h22~min \\
$\symfamily{R180}$, part 3/4 & 5h7min & 23h58min \\
$\symfamily{M90}$& 4h10min & 4h33min \\
$\symfamily{M45}$ & 3min & 5min \\\hline
\end{tabular}
\caption{Wall-clock durations of the symmetry computations, with 64 allocated CPU cores per job.
For resumed jobs, durations are summed over executions. Values are reported to minute precision.}
\label{tab:symmetry-times}
\end{table}

The timings reported here concern the fixed-polyomino and symmetry computations.
Separate timings were not recorded for $\symfamily{R90C}$, $\symfamily{R90V}$, or the subsequent
evaluation of the Burnside formulas.

\section{Computational results}

In this section, we present the new counts in tabular form.
Our results agree with the previously reported values for all sizes covered by the corresponding tables in \cite{Shirakawa2025}.
Our fixed-polyomino counts also agree with the values reported in \cite{BarequetBenShachar2026b}, 
including the corrected value of $\Fixed(67)$.

Table~\ref{tab:new-main-counts} lists $\Free(n)$ and $\OneSided(n)$ for $60\le n\le72$, 
together with the two new fixed-polyomino counts $\Fixed(71)$ and $\Fixed(72)$.
Previously known fixed-polyomino counts for $n\le70$ are omitted.

\begin{table}[p]
\centering
\begingroup
\fontsize{7.5}{9.5}\selectfont
\setlength{\tabcolsep}{3pt}
\begin{tabular}{rrr}
\hline
$n$ & $\Free(n)$ & $\OneSided(n)$ \\
\hline
60 & 2199420015723259669721341156979060 & 4398840031446519278919019787178093 \\
61 & 8790502872229969803946278919697534 & 17581005744459939481956138970386486 \\
62 & 35142563742067654789788802816574689 & 70285127484135309339676030943063538 \\
63 & 140528275750262686154839455972995901 & 281056551500525371810494868849990221 \\
64 & 562083840826214606775087359986912183 & 1124167681652429212598603529357679614 \\
65 & 2248755810334072632729524762747880204 & 4497511620668145263479031810409964484 \\
66 & 8998791139518449793048654663720632852 & 17997582279036899582320435345505178836 \\
67 & 36018342242010443474679381676694883956 & 72036684484020886941499906417880058473 \\
68 & 144197614369951747493373339581733342120 & 288395228739903494971746690257175619474 \\
69 & 577410255947978616215650425834828725216 & 1154820511895957232400089256309688341302 \\
70 & 2312599080735713908888646175399009659099 & 4625198161471427817717684682033117518224 \\
71 & 9264097678383677002489326716666403241025 & 18528195356767354004854624080869559279050 \\
72 & 37118499644221535381352665036598067865380 & 74236999288443070762468327651972441525970 \\
\hline
\multicolumn{3}{c}{New fixed-polyomino counts} \\
\multicolumn{3}{c}{$\Fixed(71)=74112781427069416019204386810130819471338$} \\
\multicolumn{3}{c}{$\Fixed(72)=296947997153772283049001170101499530658328$} \\
\hline
\end{tabular}
\endgroup
\caption{New counts of free, one-sided, and fixed polyominoes.}
\label{tab:new-main-counts}
\end{table}

Table~\ref{tab:new-symmetry-counts} gives the additional symmetry counts used in Lemma~\ref{lem:Burnside}.
For $\symfamily{M90}$ and $\symfamily{M45}$, we omit the previously known values for $n\le60$ and $n\le66$, respectively.
For the three $180^\circ$ rotation types, we give the new values for $60\le n\le72$, 
omitting the zero values of $\symfamily{R180M}(n)$ and $\symfamily{R180V}(n)$ for odd $n$.
A dash denotes an omitted previously known or zero value. 
All symmetry counts are taken up to translation only and include polyominoes with additional symmetries.

We omit a separate column for $\symfamily{M90V}$, since $\symfamily{M90V}(2k)=\Fixed(k)$ and $\symfamily{M90V}(2k+1)=0$; 
thus, all its values for $n\le72$ follow from previously known fixed-polyomino counts.
The previously known values of $\symfamily{R90C}$ and $\symfamily{R90V}$ are also omitted.

\begin{table}[p]
\centering
\begingroup
\scriptsize
\setlength{\tabcolsep}{4pt}
\textnormal{(a) Reflection symmetry}\\[4pt]
\begin{tabular}{rrr}
\hline
$n$ & $\symfamily{M90}(n)$ & $\symfamily{M45}(n)$ \\
\hline
61 & 182423835468269114 & --- \\
62 & 328966680042234506 & --- \\
63 & 724581825513549284 & --- \\
64 & 1308270267508850798 & --- \\
65 & 2879739442356493789 & --- \\
66 & 5205651302528553268 & --- \\
67 & 11451554659279925320 & 4266159211739493558 \\
68 & 20723949584412444688 & 4710474299053915682 \\
69 & 45562547510057471690 & 16860643209880746570 \\
70 & 82542687783968841018 & 18644717530818630796 \\
71 & 181372610638633969540 & 66686094287860436460 \\
72 & 328914449055664334291 & 73847680576312124654 \\
\hline
\end{tabular}

\medskip
\textnormal{(b) $180^\circ$ rotation symmetry}\\[4pt]
\begin{tabular}{rrrr}
\hline
$n$ & $\symfamily{R180C}(n)$ & $\symfamily{R180M}(n)$
    & $\symfamily{R180V}(n)$ \\
\hline
60 & 8799475720692402 & 84832511089759404 & 34781678682411048 \\
61 & 210174787044287374 & --- & --- \\
62 & 35314186539986938 & 338729817384512688 & 138973126432505228 \\
63 & 838970377476893422 & --- & --- \\
64 & 141760480848748369 & 1353245255503304285 & 555559273399502783 \\
65 & 3350801724691573155 & --- & --- \\
66 & 569207945412562900 & 5409007995361298950 & 2221959821577283358 \\
67 & 13389758925336116348 & --- & --- \\
68 & 2286087340672559182 & 21630374026112788312 & 8890707275472466316 \\
69 & 53531052184564034510 & --- & --- \\
70 & 9183688164160710980 & 86537448535825008620 & 35589330954315943862 \\
71 & 214109513347417644862 & --- & --- \\
72 & 36901186668760094828 & 346359509474291182515 & 142520300767338107846 \\
\hline
\end{tabular}
\endgroup
\caption{New counts of fixed polyominoes invariant under the specified symmetries. 
Previously known values and the indicated zero values are omitted.}
\label{tab:new-symmetry-counts}
\end{table}

\clearpage
\bibliographystyle{plain}
\bibliography{references}

\end{document}